\documentclass[12pt,twoside,leqno]{amsart}

\usepackage{amsmath,amssymb}
\usepackage{iftex}
\ifPDFTeX
  \usepackage[T1]{fontenc}
  \usepackage{tgtermes}
\else
  \usepackage[no-math]{fontspec}
  \IfFontExistsTF{Times New Roman}{%
    \setmainfont{Times New Roman}[
      SmallCapsFont={texgyretermes-regular.otf},
      SmallCapsFeatures={Letters=SmallCaps}]
  }{%
    \setmainfont{texgyretermes}[
      Extension=.otf, UprightFont=*-regular, ItalicFont=*-italic,
      BoldFont=*-bold, BoldItalicFont=*-bolditalic]%
  }
\fi
\usepackage[letterpaper,left=1in,top=1.35in,textwidth=6.5in,
            textheight=8.4in,headheight=10pt,headsep=14pt,
            footskip=12pt]{geometry}
\usepackage[hidelinks,bookmarksnumbered]{hyperref}
\hypersetup{
  pdftitle={Simple supermodules of the Lie superalgebra D(n)
    with p-characters of heights two and three},
  pdfauthor={Yi-Lin Zhou, Miao-Miao Ren, and Zi-Dong Gao},
  pdfsubject={Generalized reduced representations of D(n) in prime characteristic}
}

\allowdisplaybreaks[1]
\numberwithin{equation}{subsection}

\newtheorem{theorem}{Theorem}[section]
\newtheorem{proposition}[theorem]{Proposition}
\newtheorem{lemma}[theorem]{Lemma}
\newtheorem{corollary}[theorem]{Corollary}
\theoremstyle{definition}
\newtheorem{definition}[theorem]{Definition}

\newcommand{\F}{\mathbb F}
\newcommand{\g}{\mathfrak g}
\newcommand{\Dn}{\mathcal D(n)}
\newcommand{\Zn}{\mathcal Z(n)}
\newcommand{\ev}{\bar 0}
\newcommand{\od}{\bar 1}
\newcommand{\Lchi}{L_\chi^0}
\newcommand{\Kchi}{K_\chi}
\DeclareMathOperator{\Span}{span}
\DeclareMathOperator{\ad}{ad}
\DeclareMathOperator{\height}{ht}
\DeclareMathOperator{\Ann}{Ann}
\DeclareMathOperator{\rad}{rad}
\DeclareMathOperator{\End}{End}

\title[Simple $\mathcal D(n)$-supermodules at heights two and three]
{Simple supermodules of the Lie superalgebra $\mathcal D(n)$
with $p$-characters of heights two and three}

\author{Yi-Lin Zhou}
\author[Miao-Miao Ren]{Miao-Miao Ren\textsuperscript{*}}
\author{Zi-Dong Gao}

\thanks{School of Mathematics, Northwest University, Xi'an, 710127, Shaanxi, P.R. China}
\thanks{\textsuperscript{*}Miao-Miao Ren (corresponding author),
  \href{mailto:miaomiaoren@nwu.edu.cn}{\texttt{miaomiaoren@nwu.edu.cn}}}
\thanks{Yi-Lin Zhou, \href{mailto:zhou990619@163.com}{\texttt{zhou990619@163.com}}\qquad
  Zi-Dong Gao, \href{mailto:zidonggao@yeah.net}{\texttt{zidonggao@yeah.net}}}
\thanks{The abstract and main text contain 3,325 words, excluding formulas and headings}

\begin{document}
\raggedbottom

\begin{abstract}
Let $\mathfrak g=\mathcal D(n)$ be a simple Lie superalgebra over an algebraically closed field of characteristic $p>3$. For each $p$-character $\chi$ of height two or three, we use Whittaker vectors to classify the simple generalized $\chi$-reduced $\g$-supermodules up to even isomorphism. Each has dimension $4p^{n+1}$. At height two, the unique simple supermodule is of type~$Q$ and splits into two nonisomorphic simple ordinary modules upon forgetting the grading. At height three, the two simple supermodules are of type~$M$ and differ by a parity shift. Their underlying ordinary modules are simple and isomorphic. We also determine weight multiplicities and annihilators.
\end{abstract}
\maketitle

\section{Introduction}\label{sec:introduction}

By Kac's classification~\cite{Kac}, every finite-dimensional simple Lie superalgebra over $\mathbb C$ is either classical or of Cartan type. Both types also occur among simple modular Lie algebras~\cite{KS,Strade}. A basic problem in the representation theory of Lie superalgebras in prime characteristic is to classify the simple modules with a given $p$-character and determine their dimensions.

Restricted representations of $\mathfrak{gl}(m\mid n)$ are closely related to representations of the first Frobenius kernel of $\mathrm{GL}(m\mid n)$~\cite{ZhengShu}.
For the basic classical Lie superalgebras considered in~\cite{PanShu}, every simple restricted module is, up to parity shift, a quotient of a baby Verma module. For
$\mathfrak q(n)$ with a semisimple $p$-character, the same description holds after a compatible triangular decomposition is chosen~\cite{WZII}. For $\mathfrak{sl}(1\mid n+1)$, Yao~\cite{YaoA} gave a sufficient condition for a baby Kac module to be simple. Under the hypotheses on $p$ in~\cite{WZ,ZhaoIII}, the super Kac--Weisfeiler property for basic classical Lie superalgebras imposes divisibility conditions on the dimensions of modules with a fixed $p$-character. Further work concerns the sharpness of these lower bounds~\cite{ZengShu,ZengShuW} and the maximal dimension of a simple module as the $p$-character varies~\cite{ShuKW}.

For Lie superalgebras of Cartan type, Kac modules are often induced from the nonnegative part of a $\mathbb Z$-grading~\cite{DuanShu,SZ}. Yao~\cite{YaoS} established an irreducibility criterion for restricted baby Kac modules over $\overline S(m,n,\mathbf 1)$. Similar criteria are known for restricted Kac modules over $H(n)$~\cite{YaoShuH} and over the contact and Hamiltonian Lie superalgebras of odd type~\cite{WangLiu,YuanLiu}. In the nonrestricted case, Shu and Zhang~\cite{SZ} constructed simple Kac modules for $W(m,n,\mathbf 1)$ with nonsingular $p$-characters of height at least two. Yao~\cite{YaoSH} obtained analogous results for simple Lie superalgebras of special and Hamiltonian type.

Let $\F$ be an algebraically closed field of characteristic $p>3$, and let $n$ be a positive integer. The Zassenhaus superalgebra $\Zn$ contains a simple Lie superalgebra $\g=\Dn$ whose even part is isomorphic to the Zassenhaus algebra. The simple $\Zn$-modules with $p$-characters of height at most one were classified in~\cite{Yao,YC,YSL}. Yao and Zhou~\cite{YZ} described the simple $\Dn$-modules in the same range of heights. In this range, $\chi$ vanishes on the filtration term $\g_1$ (see \S~2.3), and the generalized $\chi$-reduced Kac modules $\Kchi(\lambda)$ are induced from the one-dimensional $\g_0$-modules $\Lchi(\lambda)$, where
$\lambda\in\Lambda_\chi$~\cite{YZ}.

The present paper is devoted to the representations of $\Dn$ with $p$-characters of heights two and three. For each such $p$-character $\chi$, we classify the simple
$U_\chi(\g)$-supermodules up to even isomorphism. At height two, the generalized $\chi$-reduced Kac module $\Kchi$ is the unique simple supermodule and is of type~$Q$ (Theorem~\ref{thm:two}). At height three, there are precisely two simple supermodules, $\Kchi$ and its parity shift $\Pi\Kchi$, both of type~$M$ (Theorem~\ref{thm:three}). In either case, every simple supermodule has dimension $4p^{n+1}$, and each weight $\lambda\in\Lambda_\chi$ occurs with multiplicity $2p^n$ in each parity (Corollary~\ref{cor:weights}). We also classify the simple ordinary $U_\chi(\g)$-modules, obtaining two isomorphism classes at height two and one at height three (Propositions~\ref{prop:ordinary-two} and~\ref{prop:ordinary-three}).

This paper is organized as follows. In Section~\ref{sec:preliminaries}, we recall the realization of $\Dn$ as a subalgebra of $\Zn$ and review the basic
notions of generalized restricted Lie superalgebras and generalized $\chi$-reduced modules. In Section~\ref{sec:kac}, we construct $\Kchi$ by induction in two stages and determine its Whittaker space. For $t=\height(\chi)-1$, the element $y_t$ is invertible in $U_\chi(\g_0)$, so the relation $[y_0,y_t]=ty_t$ rules out one-dimensional modules over this algebra. Since $\chi$ vanishes on $[\g_1,\g_1]$, we start with the one-dimensional $\g_1$-module $\F v$ afforded by $\chi$ and set
\[
  \Lchi=U_\chi(\g_0)\otimes_{U_\chi(\g_1)}\F v,\qquad
  \Kchi=U_\chi(\g)\otimes_{U_\chi(\g_0)}\Lchi.
\]
We prove that both modules are simple and that their common Whittaker space is $\F v\oplus\F z_0v$ at height two and $\F v$ at height three. The distinction between the two cases stems from the identity $z_1z_0v=3\chi(y_2)v$. In Sections~\ref{sec:two} and~\ref{sec:three}, we use this description of the Whittaker space to establish the classification at heights two and three, respectively. In each case, we also determine the annihilators of the simple modules and describe the semisimple quotient of
$U_\chi(\g)$ (Corollaries~\ref{cor:image-two} and~\ref{cor:image-three}).

\section{Preliminaries}\label{sec:preliminaries}

Throughout this paper, all vector spaces and algebras are over $\F$. For a homogeneous element $x$, we denote its parity by $\bar{x}\in\mathbb Z_2$. Unless otherwise stated, all modules are finite-dimensional left supermodules, all submodules are graded, and all module isomorphisms are even. By an \emph{ordinary module} over an associative superalgebra $A$ we mean a finite-dimensional left module over the underlying ungraded algebra of $A$. We write $\rad A$ for the Jacobson radical of that algebra.

\subsection{The simple Lie superalgebra
\texorpdfstring{$\Dn$}{D(n)}}

We recall the realization of $\Dn$ as a Lie subsuperalgebra of the Zassenhaus superalgebra $\Zn$~\cite[\S\S~2.3--2.4]{YZ}.

Let $\mathfrak A(n)$ denote the truncated divided power algebra in one variable (see also~\cite{ZhangLiu}). The divided powers $x^i$, $0\leq i<p^n$, form an $\F$-basis of $\mathfrak A(n)$, with multiplication given by
\[
  x^i x^j=\binom{i+j}{i}x^{i+j}
  \qquad (0\leq i,j<p^n),
\]
where we adopt the convention that $x^k=0$ for $k<0$ or $k\geq p^n$.

Let $\bigwedge(1)$ be the Grassmann superalgebra on one odd generator $\xi$, and set
\[
  \Pi(n)=\mathfrak A(n)\otimes_{\F}\bigwedge(1),
\]
where $\mathfrak A(n)$ is regarded as purely even. Define the even superderivation $D$ and the odd superderivation $\partial$ of $\Pi(n)$ by
\[
  D(x^i\xi^j)=x^{i-1}\xi^j,\qquad
  \partial(x^i\xi^j)=jx^i
  \qquad (0\leq i<p^n,\ j=0,1).
\]
The special superderivations of $\Pi(n)$ are the operators $fD+g\partial$ with $f,g\in\Pi(n)$. Under the supercommutator they form the \emph{Zassenhaus superalgebra}
\[
  \Zn=\Pi(n)D\oplus\Pi(n)\partial.
\]
%definition 2.1
\begin{definition}[{\cite[Definition~2.1 and Proposition~2.6]{YZ}}]
\label{def:D}
Fix a square root $\sqrt{2}$ of $2$ in $\F$. For $-1\leq i\leq p^n-2$, set
\[
  y_i=x^{i+1}D+\tfrac12 x^i\xi\partial,\qquad
  z_i=\tfrac{1}{\sqrt{2}}
  \bigl(x^{i+1}\xi D+x^{i+1}\partial\bigr).
\]
Let $\g=\Dn$ be the Lie subsuperalgebra of $\Zn$ with even and odd parts given by
\[
  \g_{\ev}=\Span_\F\{y_i\mid -1\leq i\leq p^n-2\},\qquad
  \g_{\od}=\Span_\F\{z_i\mid -1\leq i\leq p^n-2\}.
\]
\end{definition}

By~\cite[Proposition~2.2 and Remark~2.3]{YZ}, $\g$ is simple and its even part $\g_{\ev}$ is isomorphic to the Zassenhaus algebra.

We adopt the convention that $y_k=z_k=0$ for $k<-1$ or $k>p^n-2$, and that $\binom{a}{b}=0$ for $a\geq0$ and $b\notin\{0,\ldots,a\}$. For $-1\leq i,j\leq p^n-2$,
a direct computation of the supercommutators in $\Zn$ yields          
\begin{equation}\label{eq:brackets}
\begin{aligned}
  {}[y_i,y_j]
  &=\left(\binom{i+j}{j-1}
    -\binom{i+j}{i-1}\right)y_{i+j},
  && i+j\geq0,\\
  {}[y_i,z_j]
  &=\left(\binom{i+j+1}{j}
    -\frac12\binom{i+j+1}{i}\right)z_{i+j},
  && i+j\geq-1,\\
  {}[z_i,z_j]
  &=\binom{i+j+2}{i+1}y_{i+j+1}.
\end{aligned}
\end{equation}
Since $y_{-1}=D$, we have
\begin{equation}\label{eq:lower}
  [y_{-1},y_j]=y_{j-1},\qquad
  [y_{-1},z_j]=z_{j-1}.
\end{equation}
In particular, we shall make frequent use of the following relations
\begin{equation}\label{eq:basic}
\begin{aligned}
  {}[y_0,y_j]&=jy_j,
  & [y_0,z_j]&=(j+\tfrac12)z_j,\\
  {}[y_j,z_{-1}]&=-\tfrac12 z_{j-1},
  & [y_j,z_0]&=\tfrac{1-j}{2}z_j,\\
  {}[z_j,z_{-1}]&=y_j,
  & [z_j,z_0]&=(j+2)y_{j+1}.
\end{aligned}
\end{equation}
%2.2
\subsection{Generalized \texorpdfstring{$\chi$}{chi}-reduced modules}

The notion of a generalized restricted Lie algebra was introduced by Shu~\cite{Shu97} in the study of graded Lie algebras of Cartan type and subsequently applied to the Zassenhaus algebra~\cite{Shu}. We recall the corresponding notions for Lie superalgebras following~\cite[\S~2.2]{YZ}.

Let $\mathfrak a=\mathfrak a_{\ev}\oplus\mathfrak a_{\od}$ be a finite-dimensional Lie superalgebra. We say that $\mathfrak a$ is \emph{generalized restricted} if
$\mathfrak a_{\ev}$ is a generalized restricted Lie algebra and $\mathfrak a_{\od}$ is a generalized restricted $\mathfrak a_{\ev}$-module under the adjoint action.
More precisely, there exist an ordered basis $E=(e_i)_{i\in I}$ of $\mathfrak a_{\ev}$, a tuple $\mathbf{s}=(s_i)_{i\in I}$ of positive integers and a generalized restricted map
\[
  \varphi_{\mathbf{s}}\colon E\longrightarrow\mathfrak a_{\ev},
  \qquad e_i\longmapsto e_i^{\varphi_{\mathbf{s}}},
\]
such that
\[
  (\ad e_i)^{p^{s_i}}(x)
  =\ad(e_i^{\varphi_{\mathbf{s}}})(x)
  \qquad(i\in I,\ x\in\mathfrak a).
\]
We denote the resulting generalized restricted Lie superalgebra by $(\mathfrak a,E,\varphi_{\mathbf{s}})$. In particular, every restricted Lie superalgebra $(\mathfrak a,[p])$ is generalized restricted with respect to any ordered basis $E$ of $\mathfrak a_{\ev}$, with $s_i=1$ for all $i\in I$ and $\varphi_{\mathbf{s}}=[p]|_E$.

As in the restricted case~\cite{StradeF}, the elements
\[
  e_i^{p^{s_i}}-e_i^{\varphi_{\mathbf{s}}},
  \qquad i\in I,
\]
are even and central in the universal enveloping algebra $U(\mathfrak a)$. Indeed, for $x\in\mathfrak a$,
\[
 [e_i^{p^{s_i}},x]=(\ad e_i)^{p^{s_i}}(x)
                 =[e_i^{\varphi_{\mathbf{s}}},x].
\]
On a simple supermodule $M$, each such central element acts as a scalar, since any nonzero eigenspace is a graded submodule. The Frobenius map on $\F$ is bijective. Taking the unique $p^{s_i}$-th root of the corresponding scalar for each $i$ defines a unique linear functional $\chi\in\mathfrak a_{\ev}^*$ by its values on $E$, so that
\[
  \bigl(e_i^{p^{s_i}}-e_i^{\varphi_{\mathbf{s}}}\bigr)v
  =\chi(e_i)^{p^{s_i}}v
  \qquad(i\in I,\ v\in M).
\]
We call $\chi$ the \emph{$p$-character} of $M$ and identify it with its extension to $\mathfrak a$ that vanishes on $\mathfrak a_{\od}$.

For a fixed $\chi\in\mathfrak a_{\ev}^*$, an $\mathfrak a$-module satisfying the above relations is called a \emph{generalized $\chi$-reduced module}. Let $J_\chi$ be the two-sided ideal of $U(\mathfrak a)$ generated by
\[
  e_i^{p^{s_i}}-e_i^{\varphi_{\mathbf{s}}}
  -\chi(e_i)^{p^{s_i}},
  \qquad i\in I.
\]
The quotient algebra
\[
  U_\chi(\mathfrak a,E,\varphi_{\mathbf{s}})
  =U(\mathfrak a)/J_\chi
\]
is called the \emph{generalized $\chi$-reduced enveloping algebra} of $\mathfrak a$ and is abbreviated to $U_\chi(\mathfrak a)$. The generalized $\chi$-reduced
$\mathfrak a$-modules are precisely the $U_\chi(\mathfrak a)$-modules. When $\chi=0$, they are called \emph{generalized restricted modules}.

We now specialize to $\g=\Dn$. Following~\cite[\S~2.4]{YZ}, we take
\[
  E=(y_{-1},y_0,\ldots,y_{p^n-2}),\qquad
  \mathbf{s}=(n,1,n,\ldots,n),
\]
and define the generalized restricted map $\varphi_{\mathbf{s}}$ by
\[
  y_0^{\varphi_{\mathbf{s}}}=y_0,\qquad
  y_i^{\varphi_{\mathbf{s}}}=0\quad(i\ne0).
\]
Indeed, by~\eqref{eq:basic}, $\ad y_0$ is diagonalizable with eigenvalues in $\F_p$, so that
\[
  (\ad y_0)^p=\ad y_0.
\]
For $i\ne0$, it follows from~\eqref{eq:brackets} and~\eqref{eq:lower} that $\ad y_i$ sends $y_j$ and $z_j$ to scalar multiples of $y_{i+j}$ and $z_{i+j}$, respectively. Hence $(\ad y_i)^{p^n}=0$. Thus, for any $p$-character $\chi\in\g_{\ev}^*$, the following equalities hold in $U_\chi(\g)$:
\begin{equation}\label{eq:powers}
  y_0^p-y_0=\chi(y_0)^p,\qquad
  y_i^{p^n}=\chi(y_i)^{p^n}\quad(i\ne0).
\end{equation}

%2.3
\subsection{The filtration and the height of a
\texorpdfstring{$p$}{p}-character}

For each $i\in\mathbb Z$, set
\[
  \g_i=\Span_\F\{y_j,z_j\mid -1\leq j\leq p^n-2,\ j\geq i\}.
\]
By~\eqref{eq:brackets} and~\eqref{eq:lower}, we have
\[
  [\g_i,\g_j]\subseteq\g_{i+j}
  \qquad(i,j\in\mathbb Z).
\]
Thus
\[
  \g=\g_{-1}\supset\g_0\supset\g_1\supset\cdots
  \supset\g_{p^n-2}\supset0
\]
is a descending filtration of $\g$ by Lie subsuperalgebras. Since $y_j^{\varphi_{\mathbf{s}}}\in\F y_j$ for all $j$, each $\g_i$ inherits the generalized restricted structure
of $\g$.

Following~\cite[\S~2.4]{YZ}, we define the \emph{height} of a $p$-character $\chi\in\g_{\ev}^*$ by
\[
  \height(\chi)
  =\min\{i\geq-1\mid\chi(\g_i)=0\}.
\]
In particular, $\height(\chi)=-1$ if and only if $\chi=0$. We use the same symbol $\chi$ for its restriction to $(\g_i)_{\ev}$.

\begin{lemma}\label{lem:pbw}
Fix any ordering of the homogeneous basis of $\g$ given in Definition~\ref{def:D}. The images of the ordered monomials with exponents less than $p$ on $y_0$, less
than $p^n$ on each $y_i$ with $i\ne0$, and at most one on each $z_i$ form an $\F$-basis of $U_\chi(\g)$. In particular,
\[
  \dim U_\chi(\g)=2^{p^n}p^{1+n(p^n-1)}.
\]
Moreover, for $-1\leq i<j\leq1$, the inclusion $\g_j\subseteq\g_i$ induces an injective homomorphism
\[
  U_\chi(\g_j)\longrightarrow U_\chi(\g_i),
\]
and $U_\chi(\g_i)$ is free as a right $U_\chi(\g_j)$-module.
\end{lemma}

\begin{proof}
Let $\mathcal B$ be the set of ordered monomials in $U(\g)$ satisfying the stated exponent bounds. For $-1\leq i\leq p^n-2$, set
\[
  c_i=y_i^{p^{s_i}}-y_i^{\varphi_{\mathbf{s}}}
  -\chi(y_i)^{p^{s_i}}.
\]
The elements $c_i$ are central in $U(\g)$, with leading terms $y_i^{p^{s_i}}$ in the PBW filtration. By the PBW theorem for Lie superalgebras~\cite[Theorem~2.7]{DK}, the products
\[
  \left(\prod_i c_i^{a_i}\right)m,
  \qquad a_i\in\mathbb Z_{\geq0},\quad m\in\mathcal B,
\]
form a basis of $U(\g)$, since their leading terms exhaust the standard monomial basis of $\operatorname{gr}U(\g)$ without repetition. As the $c_i$ are central and generate $J_\chi$, the products with at least one $a_i>0$ form a basis of $J_\chi$. Passing to the quotient gives the desired basis and dimension formula.

The same argument applies to $\g_0$ and $\g_1$. For each inclusion $\g_j\subseteq\g_i$, order the homogeneous basis of $\g_i$ so that the elements $y_k,z_k$ with $i\leq k<j$ precede those of $\g_j$. The resulting PBW bases show that the natural homomorphism is injective and that the ordered monomials in these elements, subject to the same exponent bounds, form a right $U_\chi(\g_j)$-basis of $U_\chi(\g_i)$.
\end{proof}

%2.4
\subsection{Parity shift and superendomorphisms}

Let $V$ and $W$ be supermodules over an associative superalgebra $A$. The \emph{parity shift} $\Pi V$ of $V$ is defined by
\[
  (\Pi V)_{\bar i}=V_{\bar i+\bar 1},\qquad
  x\cdot(\Pi v)=(-1)^{\bar x}\Pi(x\cdot v)
\]
for $\bar i\in\mathbb Z_2$, homogeneous $x\in A$ and $v\in V$. A homogeneous linear map $T\colon V\to W$ is an \emph{$A$-superhomomorphism} if
$T(xv)=(-1)^{\bar T\bar x}xT(v)$ for all such $x$ and $v$. The superspace of $A$-superhomomorphisms from $V$ to $W$ is the direct sum of the spaces of even and odd $A$-superhomomorphisms.

By Schur's lemma for superalgebras~\cite[\S~1.5]{WZ}, the superendomorphism algebra of a simple $A$-supermodule $V$ is either $\F\operatorname{id}_V$ (type~$M$) or $\F\operatorname{id}_V\oplus\F J$ (type~$Q$), where $J$ is an invertible odd superendomorphism of $V$.

%section3
\section{Generalized \texorpdfstring{$\chi$}{chi}-reduced Kac modules}\label{sec:kac}

\subsection{Simple modules for \texorpdfstring{$\g_1$}{g1}}

Fix a $p$-character $\chi\in\g_{\ev}^*$ of height two or three and put $t=\height(\chi)-1$. Then
\begin{equation}\label{eq:height}
    \chi(y_t)\ne 0,\qquad
    \chi(y_i)=0\quad(i>t).
\end{equation}
The values of $\chi$ on $y_{-1},\ldots,y_{t-1}$ are arbitrary. On the one-dimensional superspace $\F v$, with $v$ even, set \begin{equation}\label{eq:line}
    y_i v=\chi(y_i)v,\qquad z_i v=0
    \quad(1\le i\le p^n-2).
\end{equation}

%lemma3.1
\begin{lemma}\label{lem:local}
The action in~\eqref{eq:line} makes $\F v$ a $U_\chi(\g_1)$-module. The underlying associative algebra of $U_\chi(\g_1)$ is local, with Jacobson radical generated by
\[
    y_i-\chi(y_i),\qquad z_i
    \qquad (1\le i\le p^n-2).
\]
Up to even isomorphism, the only simple $U_\chi(\g_1)$-supermodules are $\F v$ and its parity shift
$\Pi(\F v)$.
\end{lemma}

\begin{proof}
For $i,j\ge 1$, both $[y_i,y_j]$ and $[z_i,z_j]$ lie in $\g_3$ by~\eqref{eq:brackets} and $[y_1,y_1]=0$. The mixed brackets are odd. We have
\[
    [\g_1,\g_1]\subseteq\g_3+\g_{\od}\subseteq\ker\chi.
\]
The action in~\eqref{eq:line} respects the bracket relations and satisfies the power relations in~\eqref{eq:powers}.

The substitution $y_i\mapsto y_i-\chi(y_i)$ preserves the bracket relations of $\g_1$, and~\eqref{eq:powers} gives $(y_i-\chi(y_i))^{p^n}=0$ for $i\ge 1$.
The assignments
\[
    \deg(y_i-\chi(y_i))=2i,\qquad
    \deg z_i=2i+1
\]
define a nonnegative $\mathbb Z$-grading on $U_\chi(\g_1)$ refining the parity grading. The change of PBW basis is unitriangular with respect to total PBW degree.

Every nonconstant monomial in the shifted generators ends in one of them. They therefore generate the positive-degree ideal as a left ideal. This ideal is nilpotent by finite-dimensionality. The quotient by it is isomorphic to $\F$, so $U_\chi(\g_1)$ is local with this ideal as its Jacobson radical. The graded nilpotent radical annihilates every simple supermodule. Placing the quotient in even or odd degree yields $\F v$ and $\Pi(\F v)$, respectively.
\end{proof}

Let $V$ be a graded or ungraded $U_\chi(\g_1)$-module. A vector $w\in V$ is called a \emph{Whittaker vector} if
\[
    y_iw=\chi(y_i)w,\qquad z_iw=0
    \qquad (1\le i\le p^n-2).
\]
By Lemma~\ref{lem:local}, the Whittaker vectors in $V$ are precisely those annihilated by $\rad U_\chi(\g_1)$. For $V\ne 0$, the last nonzero term of its radical filtration
consists of Whittaker vectors. In the graded case, this term contains a nonzero homogeneous Whittaker vector.

%lemma3.2
\begin{samepage}
\begin{lemma}\label{lem:evaluation}
For $i=-1,0$, put
\[
    M=U_\chi(\g_i)\otimes_{U_\chi(\g_1)}\F v.
\]
For any $U_\chi(\g_i)$-supermodule $V$, evaluation at $1\otimes v$ identifies the superspace of superhomomorphisms
$M\to V$ with the space of Whittaker vectors in $V$. Its inverse sends a homogeneous Whittaker vector $w$ to the map
\begin{equation}\label{eq:signed}
    T_w(u\otimes v)=(-1)^{\bar u\bar w}uw
    \qquad (u\in U_\chi(\g_i)\text{ homogeneous}).
\end{equation}
Every simple $U_\chi(\g_i)$-supermodule is a quotient of $M$ or its parity shift $\Pi M$. Every simple ordinary $U_\chi(\g_i)$-module is a quotient of the underlying
ordinary module of $M$.
\end{lemma}
\end{samepage}

\begin{proof}
The even Whittaker vector $1\otimes v$ generates $M$. Evaluation at this vector is an even injection into the Whittaker space of $V$. Let $w\in V$ be a homogeneous
Whittaker vector. By Lemma~\ref{lem:local}, the action of $U_\chi(\g_1)$ on $v$ and $w$ factors through the same purely even quotient $\F$. Formula~\eqref{eq:signed}
respects the tensor relations and defines a superhomomorphism of parity $\bar w$ sending $1\otimes v$ to $w$.

Let $V$ be simple and choose a nonzero homogeneous Whittaker vector $w\in V$. The map $T_w$ is surjective. For odd $w$, the assignment $\Pi m\mapsto T_w(m)$ defines an even epimorphism $\Pi M\to V$. For a simple ordinary module $V$, any nonzero Whittaker vector $w\in V$ yields the epimorphism $u\otimes v\mapsto uw$.
\end{proof}

%3.2
\subsection{Induction from \texorpdfstring{$\g_1$}{g1} to
  \texorpdfstring{$\g_0$}{g0}}

Set
\[
    \Lchi=U_\chi(\g_0)\otimes_{U_\chi(\g_1)}\F v
\]
and write $v$ for $1\otimes v$. Lemma~\ref{lem:pbw} gives the homogeneous basis
\begin{equation}\label{eq:basis-L}
    y_0^i z_0^j v,\qquad 0\le i<p,\quad j=0,1.
\end{equation}
Both homogeneous components have dimension $p$.
%proposition3.3
\begin{proposition}\label{prop:L}
The generalized $\chi$-reduced $\g_0$-supermodule $\Lchi$ is simple. Its Whittaker space is $\F v\oplus\F z_0v$ at height two and $\F v$ at height three.
\end{proposition}

\begin{proof}
For $1\le i\le p^n-2$, $j=0,1$ and $f\in\F[X]$, relations~\eqref{eq:basic} and~\eqref{eq:line} give
\begin{equation}\label{eq:actions-L}
\begin{aligned}
    y_i f(y_0)z_0^j v
        &=\chi(y_i)f(y_0-i)z_0^j v,\\
    z_i f(y_0)z_0^j v
        &=j(i+2)\chi(y_{i+1})f(y_0-i-\tfrac12)v.
\end{aligned}
\end{equation}

The operator $y_t-\chi(y_t)$ annihilates $v$ and $z_0v$. For $1\le b<p$ and $j=0,1$, the leading term in $y_0$ of
$(y_t-\chi(y_t))y_0^b z_0^jv$ is
\[
    -bt\chi(y_t)y_0^{b-1}z_0^jv\ne0.
\]
These leading terms are linearly independent by~\eqref{eq:basis-L}, as are the corresponding images. The kernel of $y_t-\chi(y_t)$ is precisely $\F v\oplus\F z_0v$.

On this kernel, the Whittaker relations reduce to $z_1w=0$ by~\eqref{eq:height} and~\eqref{eq:actions-L}. We have
\begin{equation}\label{eq:distinction}
    z_1z_0v=3\chi(y_2)v.
\end{equation}
For $p>3$, the right-hand side vanishes at height two and is nonzero at height three.

Every nonzero graded submodule contains a nonzero homogeneous Whittaker vector, necessarily a multiple of $v$ or $z_0v$. The latter case occurs only at height two, where $z_0^2v=y_1v=\chi(y_1)v\ne0$. In either case the submodule contains the generator $v$.
\end{proof}

%3.3kac module and its whittaker vectors

\subsection{The Kac module and its Whittaker vectors}

Inducing $\Lchi$ from $\g_0$ to $\g$ yields the generalized $\chi$-reduced Kac module
\begin{equation}\label{eq:kac}
    \Kchi=U_\chi(\g)\otimes_{U_\chi(\g_0)}\Lchi
    \cong U_\chi(\g)\otimes_{U_\chi(\g_1)}\F v,
\end{equation}
where the isomorphism $u\otimes(b\otimes v)\mapsto ub\otimes v$ is given by transitivity of induction. By Lemma~\ref{lem:pbw} and~\eqref{eq:basis-L}, $\Kchi$ has the homogeneous basis
\begin{equation}\label{eq:basis-K}
    y_{-1}^i z_{-1}^j\otimes y_0^k z_0^\ell v,\qquad
    0\le i<p^n,\quad 0\le k<p,\quad j,\ell\in\{0,1\}.
\end{equation}
Identifying $\Lchi$ with $1\otimes\Lchi$, we obtain the following decomposition of the underlying superspace
\begin{equation}\label{eq:decomp}
    \Kchi=\bigoplus_{i=0}^{p^n-1}y_{-1}^i V,\qquad
    V=\Lchi\oplus z_{-1}\Lchi.
\end{equation}

We will show that every Whittaker vector of $\Kchi$ lies in $V$ and that $\ker(z_t|_V)=\Lchi$. For $u\in\Lchi$ and $0\le j\le p^n-2$, relations~\eqref{eq:basic} give
\begin{equation}\label{eq:actions-C}
\begin{aligned}
    y_j(z_{-1}u)&=z_{-1}y_j u-\tfrac12 z_{j-1}u,\\
    z_j(z_{-1}u)&=y_j u-z_{-1}z_j u.
\end{aligned}
\end{equation}
Let $(x_j)$ denote either $(y_j)$ or $(z_j)$. For $i\ge0$ and $-1\le j\le p^n-2$, induction on $i$ using~\eqref{eq:lower} yields
\begin{equation}\label{eq:commute}
    x_j y_{-1}^i
    =\sum_{k=0}^{\min\{i,j+1\}}(-1)^k\binom{i}{k}
      y_{-1}^{i-k}x_{j-k}.
\end{equation}

%lemma 3.4
\begin{lemma}\label{lem:C}
The subspace $V$ satisfies
\[
\begin{aligned}
    y_jV &\subseteq V && (0\le j\le p^n-2),\\
    y_jV &=z_jV=0     && (t<j\le p^n-2),\\
    \ker(z_t|_V) &=\Lchi.
\end{aligned}
\]
\end{lemma}

\begin{proof}
Equations~\eqref{eq:height} and~\eqref{eq:actions-L} give $y_j\Lchi=0$ for $j>t$ and $z_j\Lchi=0$ for $j\ge t$. Applying~\eqref{eq:actions-C} to the decomposition $V=\Lchi\oplus z_{-1}\Lchi$ yields the first two assertions and, for $u,u'\in\Lchi$,
\[
    z_t(u+z_{-1}u')=y_tu'.
\]
By~\eqref{eq:powers}, $y_t^{p^n}=\chi(y_t)^{p^n}\ne0$. Thus $y_t$ is invertible and $\ker(z_t|_V)=\Lchi$.
\end{proof}

%lemma3.5
\begin{lemma}\label{lem:lowering}
If $w\in\Kchi$ satisfies $y_jw=0$ for all $t<j\le p^n-2$, then $w\in V$.
\end{lemma}

\begin{proof}
Suppose $w\notin V$. By~\eqref{eq:basis-K} and~\eqref{eq:decomp}, $w$ has a unique expansion
\[
    w=\sum_{i=0}^{m}y_{-1}^i u_i,\qquad
    u_i\in V,\quad u_m\ne0,\quad 0<m<p^n.
\]
Write $m=p^s c$ with $0\le s<n$ and $p\nmid c$. Comparing coefficients of $X^{p^s}$ in $(1+X)^m=(1+X^{p^s})^c$ over $\F_p$ gives
\[
    \binom{m}{p^s}\equiv c\not\equiv0\pmod p.
\]
For $j=t+p^s$ we have $t<j\le 2+p^{n-1}\le p^n-2$.

Expand $y_jw$ using~\eqref{eq:commute}. By Lemma~\ref{lem:C}, $y_{j-k}u_i=0$ for $k<p^s$ and $y_{j-k}u_i\in V$ for $p^s\le k\le j$. In the latter range, $i-k\le m-p^s$, with equality only for $(i,k)=(m,p^s)$. For $k=j+1$, we have $y_{-1}^{i-k}y_{j-k}=y_{-1}^{i-j}$ with $i-j<m-p^s$. The coefficient of $y_{-1}^{m-p^s}$ in $y_jw$ is
\[
    (-1)^{p^s}\binom{m}{p^s}y_tu_m.
\]
This coefficient is nonzero since $y_t$ is invertible. By the uniqueness of the expansion in~\eqref{eq:decomp}, this contradicts $y_jw=0$.
\end{proof}

%proposition3.6
\begin{proposition}\label{prop:K}
The generalized $\chi$-reduced Kac module $\Kchi$ is a simple $U_\chi(\g)$-supermodule of superdimension zero, with
\[
    \dim\Kchi=4p^{n+1},\qquad
    \dim(\Kchi)_{\ev}=\dim(\Kchi)_{\od}=2p^{n+1}.
\]
The modules $\Kchi$ and $\Lchi$ have the same Whittaker space, namely $\F v\oplus\F z_0v$ at height two and $\F v$ at height three.
\end{proposition}

\begin{proof}
For each pair $(i,k)$, the basis~\eqref{eq:basis-K} contains two vectors of each parity.

Let $w\in\Kchi$ be a Whittaker vector. By~\eqref{eq:height}, $y_jw=\chi(y_j)w=0$ for $j>t$. Lemma~\ref{lem:lowering} gives $w\in V$. By Lemma~\ref{lem:C}, $z_tw=0$ implies $w\in\ker(z_t|_V)=\Lchi$. The $U_\chi(\g_1)$-linear inclusion $\Lchi\hookrightarrow\Kchi$ preserves Whittaker vectors. Proposition~\ref{prop:L} describes the common Whittaker space.

Every nonzero graded submodule $N$ of $\Kchi$ contains a nonzero homogeneous Whittaker vector. By Proposition~\ref{prop:L}, the nonzero $U_\chi(\g_0)$-submodule $N\cap\Lchi$ equals $\Lchi$, which generates $\Kchi$.
\end{proof}

%3.4
\subsection{Weight multiplicities}

Character formulas for simple restricted modules over the special Lie superalgebra $S(n)$ and the Witt Lie superalgebra $W(n)$ appear in~\cite{ShuYao} and~\cite[\S~2.3]{SZ10}, respectively. For $\Dn$ at heights two and three, we compute the $y_0$-weight multiplicities in each parity. As in~\cite[\S~2.5]{YZ}, set
\[
    \Lambda_\chi=\{a\in\F\mid a^p-a=\chi(y_0)^p\}.
\]
For a supermodule $V$ over $U_\chi(\g_0)$ or $U_\chi(\g)$, let $V_\lambda$ denote the $\lambda$-eigenspace of $y_0$ on $V$.

%corallary3.7
\begin{corollary}\label{cor:weights}
For $\lambda\in\Lambda_\chi$ and $\bar i\in\mathbb Z_2$,
\[
    \dim(V_\lambda)_{\bar i}=
    \begin{cases}
        1,    &\text{if $V$ is a simple $U_\chi(\g_0)$-supermodule},\\
        2p^n, &\text{if $V$ is a simple $U_\chi(\g)$-supermodule}.
    \end{cases}
\]
If $V$ has graded composition length $l$ over $U_\chi(\g)$, then $\dim(V_\lambda)_{\bar i}=2lp^n$.
\end{corollary}

\begin{proof}
The $p$ distinct roots of $X^p-X-\chi(y_0)^p$ form a coset of $\F_p$ in $\F$. For any supermodule $V$ over either algebra, \eqref{eq:powers} and~\eqref{eq:height} show that $V=\bigoplus_{\lambda\in\Lambda_\chi}V_\lambda$ and $y_t$ is invertible. The relation $[y_0,y_t]=t y_t$ gives an even isomorphism $y_t\colon V_\lambda\xrightarrow{\sim}V_{\lambda+t}$. Translation by $t\in\F_p^\times$ is a $p$-cycle on $\Lambda_\chi$, giving
\[
    p\dim(V_\lambda)_{\bar i}=\dim V_{\bar i}.
\]

By Lemma~\ref{lem:evaluation}, \eqref{eq:kac} and Propositions~\ref{prop:L} and~\ref{prop:K}, the only simple supermodules up to parity shift are $\Lchi$ over $U_\chi(\g_0)$ and $\Kchi$ over $U_\chi(\g)$. The bases~\eqref{eq:basis-L} and~\eqref{eq:basis-K} give $\dim(\Lchi)_{\bar i}=p$ and $\dim(\Kchi)_{\bar i}=2p^{n+1}$.
For $V$ of graded composition length $l$ over $U_\chi(\g)$, additivity of dimension in each parity gives $\dim V_{\bar i}=2lp^{n+1}$.
\end{proof}

%444ht(x)=2
\section{Representations of \texorpdfstring{$\Dn$}{D(n)} at height two}
\label{sec:two}

%4.1
\subsection{Simple supermodules}

At height two, $\chi(y_1)\ne0$ and $\chi(y_i)=0$ for $i\ge2$. By Proposition~\ref{prop:K}, $\Lchi$ and $\Kchi$ have the same Whittaker space $\F v\oplus\F z_0v$.
The relation $z_0^2v=\chi(y_1)v$ shows that $z_0$ interchanges its even and odd lines.

%theorem4.1
\begin{theorem}\label{thm:two}
Let $\chi\in\g_{\ev}^*$ be a $p$-character of height two. Up to even isomorphism, $\Lchi$ is the unique simple $U_\chi(\g_0)$-supermodule and the generalized $\chi$-reduced Kac module $\Kchi$ is the unique simple $U_\chi(\g)$-supermodule. Their dimensions are $2p$ and $4p^{n+1}$, respectively. Both are of type $Q$ and each is isomorphic to its parity shift. The identity and an odd superendomorphism $J$ form a basis of the superendomorphism algebra of $\Kchi$, where
\[
    J(v)=z_0v,\qquad J^2(w)=-\chi(y_1)w\quad(w\in\Kchi).
\]
\end{theorem}

\begin{proof}
Simplicity and the dimension formulas follow from~\eqref{eq:basis-L} and Propositions~\ref{prop:L} and~\ref{prop:K}. Let $M$ be either supermodule. By Lemma~\ref{lem:evaluation} and~\eqref{eq:kac}, every simple supermodule over the corresponding algebra is isomorphic to $M$ or its parity shift. Evaluation at $v$ identifies the even and odd superendomorphism spaces of $M$ with $\F v$ and $\F z_0v$, respectively.

Let $J$ be the odd superendomorphism with $J(v)=z_0v$. The even superendomorphism $J^2$ is scalar, with
\[
    J^2(v)=J(z_0v)=-z_0J(v)=-\chi(y_1)v.
\]
Since $\chi(y_1)\ne0$, $J$ is invertible and $M$ is of type $Q$. The assignment $\Pi w\mapsto J(w)$ defines an even isomorphism $\Pi M\to M$, proving uniqueness.
\end{proof}

%4.2
\begin{samepage}
\subsection{Ordinary simple modules}

Let $P$ be the parity operator on $\Kchi$, given by $P(w)=(-1)^{\bar w}w$ for homogeneous $w$. Fix $d\in\F$ with $d^2=\chi(y_1)\ne0$.

\begin{proposition}\label{prop:ordinary-two}
As an ordinary $U_\chi(\g)$-module, $\Kchi$ decomposes as
\[
    \Kchi=K_{\chi,+}\oplus K_{\chi,-},\qquad
    K_{\chi,\pm}=\{w\in\Kchi\mid PJ(w)=\pm d w\}.
\]
The summands represent the two isomorphism classes of simple ordinary $U_\chi(\g)$-modules. Each has dimension $2p^{n+1}$, and $P$ interchanges them. The ordinary endomorphism algebra of $\Kchi$ is isomorphic to $\F\times\F$ and has the identity and $PJ$ as a basis.
\end{proposition}
\end{samepage}

\begin{proof}
For homogeneous $x\in U_\chi(\g)$, $(PJ)x=(-1)^{\bar x}PxJ=x(PJ)$. By Theorem~\ref{thm:two} and $PJ=-JP$, $(PJ)^2=-J^2=d^2$. The distinct roots $\pm d$ give the stated decomposition. The operator $P$ anticommutes with $PJ$ and interchanges its eigenspaces, each of dimension $\tfrac12\dim\Kchi=2p^{n+1}$.

Projecting the cyclic vector $v$ onto $K_{\chi,\pm}$ gives the respective generators
\[
    w_\pm=\tfrac12(v\pm d^{-1}PJ(v))
         =\tfrac12(v\mp d^{-1}z_0v).
\]
By Proposition~\ref{prop:K}, $w_+,w_-$ form a basis of the Whittaker space of $\Kchi$. Every nonzero ordinary submodule of $K_{\chi,\pm}$ contains a nonzero Whittaker vector (see the discussion following Lemma~\ref{lem:local}), necessarily a multiple of the generator $w_\pm$. Thus both summands are simple.
On their Whittaker lines we have
\begin{equation}\label{eq:ordinary-lines}
    z_0w_\pm=\mp d w_\pm.
\end{equation}
An isomorphism between the summands would carry one Whittaker line onto the other and commute with $z_0$, contradicting
\eqref{eq:ordinary-lines}.

Every simple ordinary $U_\chi(\g)$-module is a quotient of $\Kchi$ (Lemma~\ref{lem:evaluation} and~\eqref{eq:kac}), hence isomorphic to one of the summands. By Schur's lemma, ordinary endomorphisms of $\Kchi$ act by independent scalars on the summands. The identity and $PJ$ correspond to the basis $(1,1), (d,-d)$
of $\F\times\F$.
\end{proof}

% 4.3
\subsection{Annihilators and the semisimple quotient}

A graded primitive ideal is the annihilator of a simple supermodule. Let $H_\chi$ be the left ideal of $U_\chi(\g)$ generated by
\[
    y_i-\chi(y_i),\quad z_i\qquad(1\le i\le p^n-2).
\]
Write $Q(2p^{n+1})$ for the superalgebra of matrices
\[
    \begin{pmatrix}X&Y\\Y&X\end{pmatrix},\qquad
    X,Y\in M_{2p^{n+1}}(\F),
\]
with even part given by $Y=0$ and odd part by $X=0$.

%corollary4.3
\begin{corollary}\label{cor:image-two}
The unique graded primitive ideal of $U_\chi(\g)$ is $\Ann\Kchi$. The two ordinary primitive ideals $\Ann K_{\chi,\pm}$ are distinct maximal two-sided ideals interchanged by the parity automorphism. They satisfy
\[
\begin{aligned}
    \Ann K_{\chi,+}+\Ann K_{\chi,-}&=U_\chi(\g),\\
    \Ann K_{\chi,+}\cap\Ann K_{\chi,-}
        &=\Ann\Kchi=\rad U_\chi(\g).
\end{aligned}
\]
The ideals $\Ann\Kchi$ and $\Ann K_{\chi,\pm}$ are the largest two-sided ideals contained in $H_\chi$ and $H_\chi+U_\chi(\g)(z_0\pm d)$, respectively.

The action on $\Kchi$ identifies the semisimple quotient of $U_\chi(\g)$ with $Q(2p^{n+1})$ as a superalgebra. As ordinary algebras,
\[
\begin{aligned}
    U_\chi(\g)/\Ann K_{\chi,\pm}
        &\cong M_{2p^{n+1}}(\F),\\
    U_\chi(\g)/\Ann\Kchi
        &\cong M_{2p^{n+1}}(\F)\oplus M_{2p^{n+1}}(\F).
\end{aligned}
\]
For $\bar i\in\mathbb Z_2$,
\[
\begin{aligned}
    \dim\bigl(U_\chi(\g)/\Ann\Kchi\bigr)_{\bar i}
        &=4p^{2n+2},\\
    \dim(\Ann\Kchi)_{\bar i}
        &=2^{p^n-1}p^{1+n(p^n-1)}-4p^{2n+2},\\
    \dim\Ann\Kchi
        &=2^{p^n}p^{1+n(p^n-1)}-8p^{2n+2}.
\end{aligned}
\]
\end{corollary}

\begin{proof}
By the proof of Lemma~\ref{lem:local}, the generators of $H_\chi$ generate $\rad U_\chi(\g_1)$ as a left ideal in $U_\chi(\g_1)$. Hence
$H_\chi=U_\chi(\g)\rad U_\chi(\g_1)$. As $\F v\cong U_\chi(\g_1)/\rad U_\chi(\g_1)$, the map $u+H_\chi\mapsto uv$ identifies $U_\chi(\g)/H_\chi$ with the induced module in~\eqref{eq:kac}.
Since $(z_0\pm d)v=\pm2d\,w_\mp$ generates $K_{\chi,\mp}$, projection onto $K_{\chi,\pm}$ induces an ordinary module isomorphism
\[
    U_\chi(\g)/\bigl(H_\chi+U_\chi(\g)(z_0\pm d)\bigr)
        \cong K_{\chi,\pm}.
\]
For any left ideal $H$ of $U_\chi(\g)$, a two-sided ideal annihilates $U_\chi(\g)/H$ if and only if it is contained in $H$, since $1+H$ generates the quotient.

Theorem~\ref{thm:two} and Proposition~\ref{prop:ordinary-two} identify the graded and ordinary primitive ideals, respectively. The latter intersect in $\Ann\Kchi=\rad U_\chi(\g)$. By the density theorem~\cite[Theorem~2.5(ii)]{Etingof}, the image of $U_\chi(\g)$ on $\Kchi$ is $\End_\F(K_{\chi,+})\oplus\End_\F(K_{\chi,-})$.
The kernels $\Ann K_{\chi,\pm}$ of the two component maps are distinct maximal ideals with sum $U_\chi(\g)$.

Choose a basis of $K_{\chi,+}$ and take its image under $P$ as a basis of $K_{\chi,-}$. In these bases, conjugation by $P$ interchanges the two matrix factors. It implements the parity automorphism on the image, so the parity automorphism of $U_\chi(\g)$ interchanges the kernels of the two component maps. The even and odd parts consist of the pairs $(X,X)$ and $(Y,-Y)$, respectively. The graded algebra map
\[
    \begin{pmatrix}X&Y\\Y&X\end{pmatrix}
        \longmapsto (X+Y,X-Y)
\]
is bijective since $2$ is invertible in $\F$. The dimension formulas follow from $\dim Q(2p^{n+1})_{\bar i}=4p^{2n+2}$ and the equal numbers of even and odd PBW monomials in Lemma~\ref{lem:pbw}.
\end{proof}

%%55  ht(x)=3
\section{Representations of \texorpdfstring{$\Dn$}{D(n)} at height three}
\label{sec:three}

%5.1 simple supermodules
\subsection{Simple supermodules}

At height three, $\chi(y_1)$ is arbitrary, $\chi(y_2)\ne0$ and $\chi(y_i)=0$ for $i\ge3$. By~\eqref{eq:distinction}, $z_1z_0v=3\chi(y_2)v\ne0$. The common Whittaker space of $\Lchi$ and $\Kchi$ is the even line $\F v$ (Proposition~\ref{prop:K}).

%theorem5.1
\begin{theorem}\label{thm:three}
Let $\chi\in\g_{\ev}^*$ be a $p$-character of height three. Up to even isomorphism, the two simple supermodules over $U_\chi(\g_0)$ are $\Lchi$ and its parity shift, and those over $U_\chi(\g)$ are $\Kchi$ and its parity shift. All four are of type $M$, with dimension $2p$ in the first case and $4p^{n+1}$ in the second.
\end{theorem}

\begin{proof}
Simplicity and the dimension formulas follow from~\eqref{eq:basis-L} and Propositions~\ref{prop:L} and~\ref{prop:K}. By Lemma~\ref{lem:evaluation} and~\eqref{eq:kac}, each algebra has a unique simple supermodule up to parity shift.

Evaluation at $v$ identifies the superendomorphism space of each induced supermodule with the even line $\F v$. Every superendomorphism is scalar. Parity shift preserves this property and reverses the parity of the Whittaker line, ruling out an even isomorphism in either pair.
\end{proof}

%5.2
\subsection{Ordinary simple modules}
We now forget the grading on $\Lchi$ and $\Kchi$.

\begin{proposition}\label{prop:ordinary-three} Up to isomorphism, the unique simple ordinary modules over $U_\chi(\g_0)$ and $U_\chi(\g)$ are $\Lchi$ and $\Kchi$, respectively. Each is isomorphic to its parity shift as an ordinary module.
\end{proposition}

\begin{proof}
Every nonzero ordinary submodule of $\Lchi$ or $\Kchi$ contains a nonzero Whittaker vector (see the discussion following Lemma~\ref{lem:local}), necessarily a multiple of the generator $v$. Both modules therefore remain simple upon forgetting the grading. By Lemma~\ref{lem:evaluation} and~\eqref{eq:kac}, every simple
ordinary module over either algebra is a quotient of the corresponding induced module.

For $M=\Lchi$ or $\Kchi$, the map $M\to\Pi M$ given by $w\mapsto(-1)^{\bar w}\Pi w$ on homogeneous vectors is an ordinary module isomorphism by \S~2.4.
\end{proof}

\subsection{Annihilators and the semisimple quotient}

Define the left ideal $H_\chi$ of $U_\chi(\g)$ as in \S~4.3.

\begin{corollary}\label{cor:image-three}
The common annihilator of $\Kchi$ and its parity shift is
\[
    \Ann\Kchi=\rad U_\chi(\g)
        =\{x\in U_\chi(\g)\mid xU_\chi(\g)\subseteq H_\chi\}.
\]
It is the unique primitive ideal of $U_\chi(\g)$ in both the ordinary and the graded sense.

The action on $\Kchi$ induces a superalgebra isomorphism
\[
    U_\chi(\g)/\Ann\Kchi\cong\End_\F(\Kchi).
\]
As an ordinary algebra, the quotient is isomorphic to $M_{4p^{n+1}}(\F)$. For $\bar i\in\mathbb Z_2$,
\[
\begin{aligned}
    \dim\bigl(U_\chi(\g)/\Ann\Kchi\bigr)_{\bar i}
        &=8p^{2n+2},\\
    \dim(\Ann\Kchi)_{\bar i}
        &=2^{p^n-1}p^{1+n(p^n-1)}-8p^{2n+2},\\
    \dim\Ann\Kchi
        &=2^{p^n}p^{1+n(p^n-1)}-16p^{2n+2}.
\end{aligned}
\]
\end{corollary}

\begin{proof}
As in the proof of Corollary~\ref{cor:image-two}, $\Kchi\cong U_\chi(\g)/H_\chi$ as left modules. An element $x$ annihilates this quotient precisely when
$xU_\chi(\g)\subseteq H_\chi$. By Theorem~\ref{thm:three} and Proposition~\ref{prop:ordinary-three}, the two simple supermodules have isomorphic underlying ordinary modules. Their common annihilator is the unique graded primitive ideal and the only ordinary primitive ideal. It is therefore the Jacobson radical.

The graded action map $U_\chi(\g)\to\End_\F(\Kchi)$ has kernel $\Ann\Kchi$. It is surjective by the density theorem~\cite[Theorem~2.5(i)]{Etingof} applied to the simple
ordinary module $\Kchi$. The dimension formulas follow from $\dim\End_\F(\Kchi)_{\bar i}=2(2p^{n+1})^2$ (Proposition~\ref{prop:K}) and the equal numbers of even and odd PBW monomials in Lemma~\ref{lem:pbw}.
\end{proof}

\section*{Acknowledgments}

The first author thanks Professor Yu-Feng Yao for his guidance throughout the master's program and for his valuable advice on the height-two classification at the thesis defense.
\section*{Funding}

This work was supported by the National Natural Science Foundation of China under Grant No.12371024 and No.12571020.

\section*{Disclosure statement}

The authors declare that they have no competing interests.

\section*{Declaration of Generative AI Use}

OpenAI's ChatGPT was used to improve the English and organization of the manuscript, assist in exploring computational approaches, check the references, and review the typesetting. The authors independently reviewed the mathematical arguments and take full responsibility for the final version of the manuscript.

\raggedbottom

\end{document}